\documentclass[11pt,a4paper]{amsart}
\usepackage[T1]{fontenc}
\usepackage{lmodern,amsmath,amssymb,mathtools,microtype}
\usepackage[hmargin=28mm,vmargin=25mm]{geometry}
\usepackage{tikz,flafter,placeins}
\usepackage[hidelinks]{hyperref}
\usetikzlibrary{arrows.meta,positioning}

\newtheorem{theorem}{Theorem}[section]
\newtheorem{proposition}[theorem]{Proposition}
\newtheorem{lemma}[theorem]{Lemma}
\theoremstyle{remark}

\newcommand{\E}{\mathbb E}
\newcommand{\Prob}{\mathbb P}
\newcommand{\Var}{\operatorname{Var}}
\newcommand{\Cov}{\operatorname{Cov}}
\newcommand{\Corr}{\operatorname{Corr}}
\newcommand{\Poi}{\operatorname{Poisson}}
\newcommand{\TV}{d_{\mathrm{TV}}}
\newcommand{\dd}{\,\mathrm d}
\newcommand{\Ulaw}{\mathsf U_{n,d}}
\newcommand{\Plaw}{\mathsf P_{n,d}}

\title[An excess of cycles in the random $d$-process]{An excess of cycles in the random $d$-process}

\author{Viktor Harangi}
\address{HUN-REN Alfr\'ed R\'enyi Institute of Mathematics 
and ELTE E\"otv\"os Lor\'and University, Budapest, Hungary}
\email{harangi@renyi.hu}

\author{Krist\'of M\'arton}
\address{ELTE E\"otv\"os Lor\'and University, Budapest, Hungary}
\email{krismarton@student.elte.hu}

\thanks{The first author was supported by the National Research, Development and Innovation Office (NRDI; grant KKP 138270).}

\date{}

\begin{document}
\raggedbottom
\begin{abstract}
During the random $d$-process, we start from the empty graph and add edges uniformly at random subject to the restriction that every vertex degree remains at most $d$, stopping when no further edge can be added. We call the final graph the degree-restricted random graph. Wormald conjectured that its law is similar to that of the uniform random $d$-regular graph, in the sense of mutual contiguity. In this paper we refute this conjecture for every fixed $d\ge31$. In fact, the two models are asymptotically singular. The distinguishing statistic is the number of cycles of a suitably chosen length. In the degree-restricted model, the arrival times of two incident edges are positively correlated. This correlation propagates along paths and decays slowly enough to give rise to an excess of cycles that dominates the fluctuations of the cycle count in the uniform model.

The proof was developed through a discussion with ChatGPT.
\end{abstract}

\subjclass[2020]{05C80, 60C05}
%\keywords{Random regular graphs, degree-restricted random process, contiguity, cycle counts, local convergence}

\maketitle

\section{Introduction}\label{sec:intro}
Let $d\ge2$ be an integer. The uniform random $d$-regular graph,
obtained by choosing uniformly from all simple $d$-regular graphs
on $n$ labelled vertices, is one of the most extensively studied
models in random graph theory (see, e.g., Wormald's
survey~\cite{w99}). Another natural way to generate random
$d$-regular graphs is to start with $n$ isolated vertices and
repeatedly join a uniformly chosen pair of non-adjacent vertices
whose degrees are still less than $d$. The process stops when
no such pair remains. This is the \emph{random $d$-process},
and we call its final graph the \emph{degree-restricted random
graph}. For fixed $d$ and $nd$ even, the final graph is
$d$-regular with probability tending to $1$ as
$n\to\infty$~\cite{rw92}.
Is the resulting graph, in some asymptotic sense, similar to
a uniformly chosen $d$-regular graph?

Write $\Ulaw$ for the uniform law on simple $d$-regular graphs
with vertex set $[n]$ and $\Plaw$ for the law of the final graph
of the $d$-process, both viewed as probability measures on simple
graphs on $[n]$. 
Wormald~\cite[Conjecture~6.3]{w99} conjectured that these two laws
are mutually contiguous: for every sequence of graph events $(A_n)$,
\[
 \Plaw(A_n)\longrightarrow0\quad\Longleftrightarrow\quad
 \Ulaw(A_n)\longrightarrow0.
\]
%(The original conjecture is formulated with the degree-restricted model conditioned on regularity, but this makes no asymptotic difference.)

We disprove this conjecture for sufficiently large degrees.
In fact, one can distinguish the two models with probability
tending to $1$.

\begin{theorem}\label{thm:main}
Let $C_\ell(H)$ be the number of cycles\footnote{Throughout, cycles are assumed to be simple (no repeated vertices) and not necessarily induced.} of length $\ell$ in a graph $H$.

For every integer $d\ge31$, there exist $\beta>\sqrt{d-1}$ and a sequence of even integers $\ell(n)\ge4$ with $\ell(n)\to\infty$ such that the events
\begin{equation}\label{eq:test}
 A_n=\left\{H:C_{\ell(n)}(H)>
 \frac{(d-1)^{\ell(n)}}{2\ell(n)}+\frac{\beta^{\ell(n)}}{8\ell(n)}\right\}
\end{equation}
satisfy $\Ulaw(A_n)\to0$ and $\Plaw(A_n)\to1$. In particular, their total variation $\TV(\Plaw,\Ulaw)$ converges to $1$, and neither sequence of laws is contiguous with respect to the other.
\end{theorem}

\subsection*{Why more cycles?}
The two models have the same local limit: the infinite $d$-regular tree (see Appendix~\ref{app:terminal-local}). In other words, looking at bounded neighbourhoods of a typical vertex does not reveal the difference between the models. 

Let us temporarily retain the history of the $d$-process by labelling each edge with the time at which it was added.\footnote{We use \emph{labelled} and \emph{unlabelled} to refer only to these edge-time labels; the vertex set $[n]$ is unchanged.} After a deterministic change of time, the $d$ incident edge times at the root of the limiting tree have the following description: draw a random interval $[0,Z]$, then place $d$ independent uniform points in it. A late edge gives evidence that the interval is long, in which case the other edges incident to the root tend to be late as well. Following a non-backtracking path transports this dependence from one vertex to the next.

To see why this matters for cycles, consider the instant at which
a cycle is completed. All its other edges form a simple path,
and both endpoints of the path must still have room for one more
edge. The rate at which paths turn into cycles can be computed
from the joint law of their edge times and the probability that
their endpoints are still unsaturated. We first let $n\to\infty$
at fixed cycle length and time, and then let time tend to infinity.
We will show that the relative excess in the expected 
number of cycles of length $2s$, compared to the uniform model,
is precisely the squared distance (in the sense of chi-squared divergence)
between the joint law of the time-labels corresponding to two edges at distance $s$ 
and the law of two independent edge times.
It is the persistence of time correlations along paths that
creates the excess. For sufficiently large $d$, these correlations
decay slowly enough for the excess to dominate the fluctuations
in the uniform model.

In the uniform model, for each fixed $\ell\ge3$, the cycle count converges in law to a Poisson variable of mean
\begin{equation}\label{eq:uniform}
 \lambda_\ell=\frac{(d-1)^\ell}{2\ell}
 \qquad\text{\cite{w81}}.
\end{equation}
Its standard deviation is $\sqrt{\lambda_\ell}=(d-1)^{\ell/2}/\sqrt{2\ell}$. An extra contribution of order $\beta^\ell/\ell$, for $\beta>\sqrt{d-1}$, eventually dominates these fluctuations. It suffices to show that enough cycles have appeared by a sufficiently late, but fixed, time; any further cycles formed by the process can only help us.

Here is the probabilistic criterion on which the proof rests. Let $Z$ be the sum of $d+1$ independent mean-one exponential variables, and let $U,V$ be independent uniform variables on $[0,1]$, independent also of $Z$. Set
\begin{equation}\label{eq:pair}
 X=ZU,\qquad Y=ZV.
\end{equation}
Write $\nu$ for the common marginal law of $X$ and $Y$.

\begin{proposition}[Correlation criterion]\label{prop:criterion}
Let $d\ge2$. If some real function $h\in L^2(\nu)$ of positive variance satisfies
\begin{equation}\label{eq:criterion}
 \Corr(h(X),h(Y))>\frac1{\sqrt{d-1}},
\end{equation}
then the separation stated in Theorem~\ref{thm:main} holds for this $d$, with $\beta=(d-1)\Corr(h(X),h(Y))$.
\end{proposition}

The pair $(X,Y)$ describes two successive edge times along a typical non-backtracking walk on the time-labelled limiting tree. The criterion asks whether the time of one edge carries sufficiently much information, as detected by a single observable $h$, about the next. Finding such an observable is elementary: we will see why powers of order $\sqrt d$ are appropriate, and verify that $h(x)=x^{\lfloor\sqrt d\rfloor+1}$ works for every $d\ge31$.

\subsection*{Related work}
Ruci\'nski and Wormald introduced and studied random graph processes with degree restrictions in~\cite{rw92}. They also proved connectivity of the final graph for fixed $d\ge3$~\cite{rw02}; a recent balls-in-bins analysis~\cite{rw26} gives finer information about the attainment of regularity. For $d=2$, the limiting short-cycle distributions were obtained in~\cite{rw97}, with Poisson means that do not necessarily agree with those of the uniform model. Further results on the number of cycles and Hamiltonicity in this case appear in~\cite{twz}. These results help explain the motivation for the contiguity conjecture in~\cite{w99}.

For the degree-restricted process with vertex-dependent bounds, Molloy, Surya and Warnke~\cite{msw} proved asymptotic separation from the uniform graph with the corresponding degree sequence for bounded degree sequences that are not nearly regular. Their distinguishing statistic involves the prescribed degrees at the endpoints of edges and is unavailable when all constraints equal $d$. For the regular case, we instead exploit the times at which the edges are formed, even though the distinguishing statistic itself does not use those times.

R\'ath, Sz\H{o}ke and Warnke~\cite{rsw} established local convergence for the degree-constrained process on high-degree almost regular host graphs. They describe the limit by a Poisson weighted infinite tree and, equivalently, a multitype branching process; their branching operator characterizes the emergence of a giant component. Our local description is a specialization of this framework. In the regular case it takes a particularly simple form in transformed time, which leads to the reversible chain in Section~\ref{sec:tree}. Our main use of the local limit is different: by counting paths ready to close, we turn the dependence between its edge times into a statistic of the unlabelled finite graph. We include the elementary special-case local convergence proof in Appendix~\ref{app:local}.

\subsection*{Organization}
In Section~\ref{sec:tree} we describe the time-labelled limiting tree and follow the edge times along a path. In Section~\ref{sec:formation} we count paths that can turn into cycles. Section~\ref{sec:correlation} converts the resulting cycle formula into the correlation criterion, and Section~\ref{sec:powers} verifies the criterion. The appendices contain the technical details of local convergence, the Poisson law and the degree threshold.

\section{Following the edges of the limiting tree}\label{sec:tree}

\subsection{The clock construction and its local limit}\label{subsec:clocks}
We first consider the process on $n$ vertices. It is convenient to embed it in continuous time. Give every unordered pair of vertices an independent exponential clock of rate $1/n$. When its clock rings, the corresponding edge is \emph{offered}: it is accepted if both vertices have degree less than $d$, and otherwise discarded. Call a vertex \emph{unsaturated} when its degree is less than $d$. Write $H_n(t)$ for the graph of accepted edges at time $t$.

Observe that a missing edge between two unsaturated vertices has not yet been offered. If it had been offered earlier, both endpoints would also have been unsaturated then, so it would have been accepted. By memorylessness, every such missing edge is offered at instantaneous rate $1/n$. Therefore, if we ignore the waiting times between accepted edges, we recover exactly the random $d$-process. In particular, $H_n(\infty)$ has law $\Plaw$.

At a fixed time $T>0$, the graph of all offers (including rejected ones) is an Erd\H{o}s--R\'enyi graph with edge probability $1-e^{-T/n}\sim T/n$. The clock times, conditional on the offered graph, are independent and asymptotically uniform on $[0,T]$. The following infinite tree simultaneously describes the limits for all finite $T$. At every vertex of a rooted tree, take a ``fresh'' rate-one Poisson process on $[0,\infty)$, independently of the processes at all other vertices; each point represents an edge to a new child, with that point as its clock time. On this tree of potential edges (the \emph{Poisson weighted infinite tree}; see Aldous and Steele~\cite{as04}), run the same acceptance rule. Let $\mathcal T(t)$ denote the root component of the accepted graph at time $t$, retaining its edge-time labels, and $\mathcal T(\infty)$ its increasing union over time.

To justify this infinite process, notice that the decision about an offer can depend only on earlier offers. In the tree of offers by time $T$, the expected number of downward paths of length $h$ from the root with decreasing labels is $T^h/h!$. There are $T^h$ candidate paths on average; each has independent continuous labels, whose $h!$ relative orderings are equally likely. Since $T^h/h!\to0$, a large bounded neighbourhood typically suffices to determine the acceptance decisions in a fixed smaller one. This is the reason that local convergence for the offered graph also gives local convergence for the accepted graph.

This observation also proves the local convergence that we will need. In the following statement, the radius of a neighbourhood is always fixed, and the root is sampled uniformly from $[n]$.

\begin{lemma}[Time-labelled local convergence]\label{lem:local}
The acceptance process on the limiting tree is well-defined. At each fixed time $t$, the time-labelled neighbourhood of a uniformly chosen vertex in $H_n(t)$ converges in distribution to the corresponding neighbourhood of $\mathcal T(t)$. The neighbourhoods of two independently and uniformly chosen vertices converge jointly to independent copies of the limit.
\end{lemma}

See Appendix~\ref{app:local} for the localization argument.
The two-root assertion will be useful in Section~\ref{sec:formation}: it ensures that the average of a bounded local statistic of the unlabelled graph over its vertices converges in probability to the expected value of that statistic at the root of the limiting tree.

\subsection{A new time coordinate}\label{subsec:time}
For the rest of Section~\ref{sec:tree}, we work entirely on the limiting tree of offers. Consider a vertex and the offers from its children (not from its parent). Call such an offer \emph{available} if the child is unsaturated just before its edge to the vertex is offered. Availability refers only to the state of the child making the offer. As long as the receiving vertex is unsaturated, every available offer is accepted. Once the receiving vertex becomes saturated, it continues to receive available offers, but none of them is accepted.

Suppose the edge from a child is offered at time $t$. Before that moment, the edge might as well be absent. Since it is the only connection of the child's descendant tree to the rest of the tree, the availability of the offer is determined entirely by events in that descendant tree. Conditional on the times of the offers to a vertex, their availability indicators are thus independent. The probability of availability at time $t$ is the probability $a(t)$ that the root of a ``fresh'' tree (an independent copy of the tree of offers, with its acceptance process) is unsaturated at time $t$.

The original offers form a rate-one Poisson process, and availability independently thins it with retention probability $a(t)$ at time $t$. Thus the available offers form a Poisson process with intensity $a(t)\dd t$. To see this directly, condition on there being $m$ offers in $[0,t]$. In random order their times are independent uniform samples on $[0,t]$. After averaging over these times, the $m$ availability indicators are independent Bernoulli variables with success probability $t^{-1}\int_0^t a(s)\dd s$. Binomial thinning of the Poisson count gives a Poisson variable of mean $\int_0^t a(s)\dd s$. The same argument on disjoint time intervals gives independent counts.

Set
\begin{equation}\label{eq:time}
 b(t)=\int_0^t a(s)\dd s,
 \qquad
 F_j(x)=\Prob(\Poi(x)<j)=e^{-x}\sum_{i=0}^{j-1}\frac{x^i}{i!},\quad j\ge1.
\end{equation}
Equivalently, if $S_j$ denotes the $j$th point of a rate-one
Poisson process, then $F_j(x)=\Prob(S_j>x)$.
Recall that $S_j$, being the sum of $j$ independent rate-one
exponential random variables, has distribution
$\operatorname{Gamma}(j,1)$ (shape $j$, rate $1$).

At the root, there is no parent edge, so the first $d$
available offers are accepted. Its degree at time $t$ is the minimum of $d$ and the number of available offers so far. Hence $a(t)=F_d(b(t))$, and consequently
\begin{equation}\label{eq:ode}
 b'(t)=F_d(b(t)),\qquad b(0)=0.
\end{equation}
There is no need to solve~\eqref{eq:ode}: the point is to use $b(t)$ as our new time coordinate. Since $F_d$ is positive, $b(t)$ is strictly increasing. It is unbounded (otherwise its derivative would be bounded below by a positive constant), and its inverse is $t(b)=\int_0^b F_d(x)^{-1}\dd x$.

\begin{figure}[htbp]
 \centering
 \begin{tikzpicture}[x=1cm,y=1cm,font=\small,
  process/.style={draw=black!70,rounded corners=2pt,minimum width=3.45cm,minimum height=.76cm,align=center},
  rate/.style={align=center},
  filter/.style={font=\footnotesize,anchor=west,align=left}]
  \node[font=\small\bfseries,align=center] at (7.0,.95)
  {Rate in\\original time $t$};
  \node[font=\small\bfseries,align=center] at (11.25,.95)
  {Rate in\\new time $b=b(t)$};  \node[process,fill=black!4] (offer) at (2.05,0) {Offers};
  \node[process,fill=black!9] (available) at (2.05,-1.45) {Available offers};
  \node[process,fill=black!15] (accepted) at (2.05,-2.9) {Accepted offers};
  \draw[-{Stealth[length=2mm]},thick] (offer.south)--(available.north);
  \draw[-{Stealth[length=2mm]},thick] (available.south)--(accepted.north);
  \node[filter] at (2.25,-.725) {child unsaturated};
  \node[filter] at (2.25,-2.175) {root unsaturated};
  \draw[black!25] (5.15,.45)--(5.15,-3.35);
  \draw[black!25] (9.15,.45)--(9.15,-3.35);
  \node[rate] at (7.0,0) {$1$};
  \node[rate] at (11.25,0) {$1/F_d(b)$};
  \node[rate] at (7.0,-1.45) {$a(t)=F_d(b(t))$};
  \node[rate] at (11.25,-1.45) {$1$};
  \node[rate] at (7.0,-2.9) {$a(t)$ until saturation,\\then $0$};
  \node[rate] at (11.25,-2.9) {$1$ until saturation,\\then $0$};
 \end{tikzpicture}
 \caption{Offers at the root of the limiting tree are independently thinned to obtain available offers, and the first $d$ available offers are accepted. The last row gives the instantaneous rate conditional on the state of the root. The change of time makes the available-offer process homogeneous.}\label{fig:offers}
\end{figure}
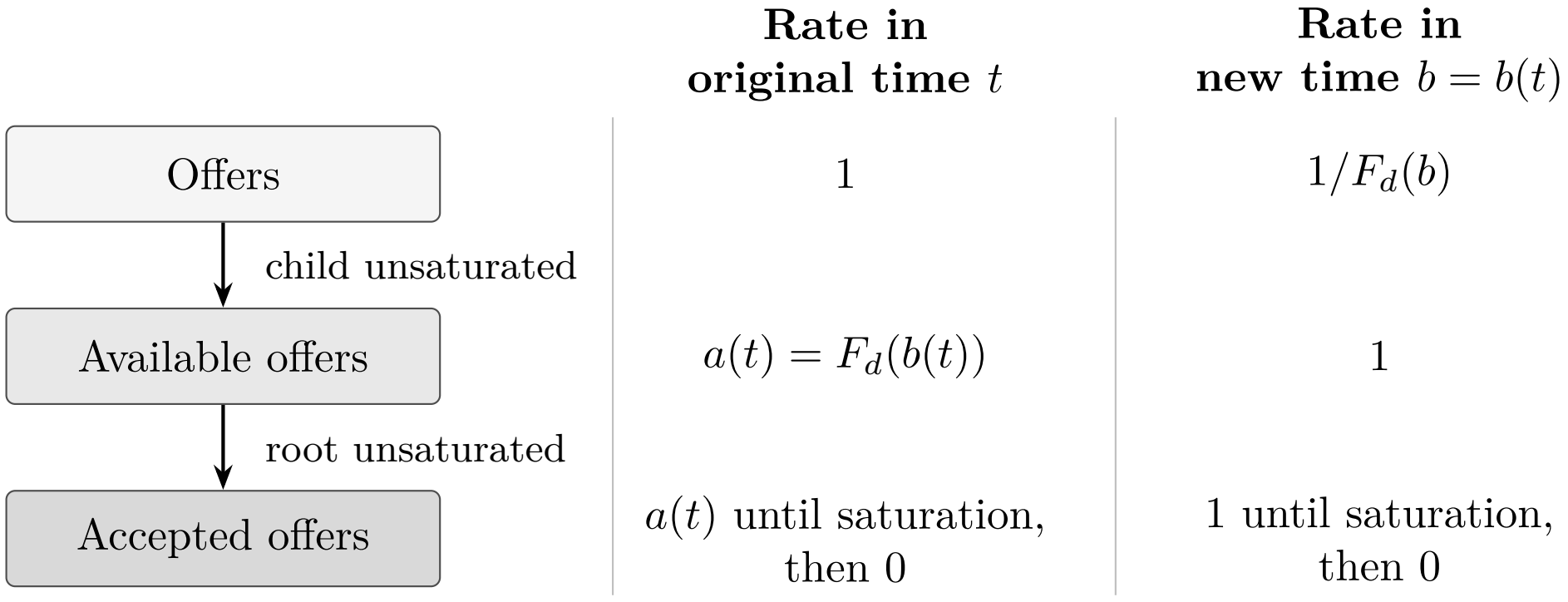

From now on, an edge's \emph{transformed time} is its time label in the $b$-coordinate. The graphs $H_n(t)$ and $\mathcal T(t)$ themselves are still indexed by the original clock time $t$. The advantage of the new coordinate is that, at each vertex of the underlying tree of offers, the available offers from its children now form a rate-one Poisson process. We will repeatedly use this simple process, which continues even after the vertex fills up. Figure~\ref{fig:offers} summarizes the three kinds of offers and their rates at the root of the limiting tree.

\FloatBarrier

\subsection{The incident edge times at the root}\label{subsec:interval}
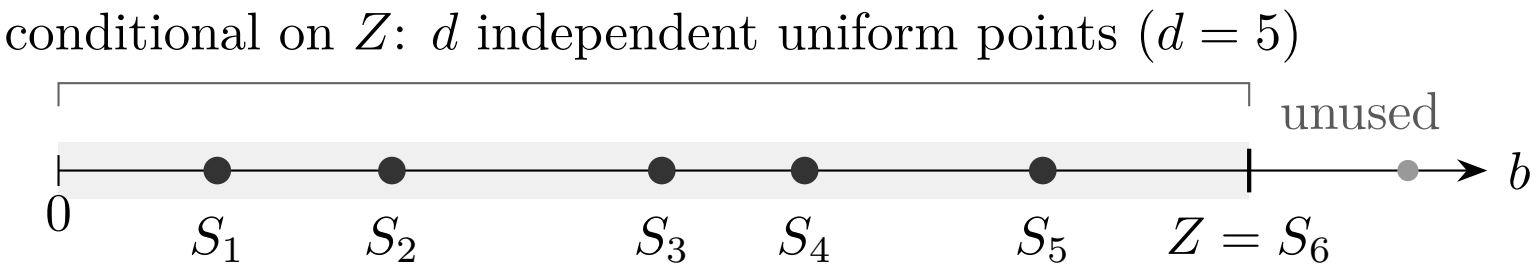
\begin{figure}[htbp]
 \centering
 \begin{tikzpicture}[x=1.05cm,y=0.85cm,font=\small]
  \fill[black!6] (0,-.22) rectangle (7.5,.22);
  \draw[-{Stealth[length=2mm]}] (0,0)--(9.0,0)
 node[right] {$b$};
  \draw (0,-.12)--(0,.12) node[below=4pt] {$0$};
  \foreach \x/\i in {1.0/1,2.1/2,3.8/3,4.7/4,6.2/5}{
    \fill[black!80] (\x,0) circle (2.6pt);
    \node[below=5pt] at (\x,0) {$S_{\i}$};
  }
  \draw[thick] (7.5,-.17)--(7.5,.17);
  \node[below=5pt] at (7.5,0) {$Z=S_6$};
  \draw[black!60] (0,.5)--(0,.68)--(7.5,.68)--(7.5,.5);
  \node[above] at (3.75,.68) {conditional on $Z$: $d$ independent uniform points ($d=5$)};
  \fill[black!40] (8.5,0) circle (2pt);
  \node[above=4pt,black!65] at (8.2,0) {unused};
 \end{tikzpicture}
 \caption{The available-offer process at the root, illustrated for $d=5$. The auxiliary endpoint $Z$ is the $(d+1)$st point, not the actual saturation time $S_d$. Its purpose is to make the accepted points conditionally independent and uniform.}\label{fig:interval}
\end{figure}

Let $S_1<S_2<\cdots$ be the transformed times of the available offers at the root. The root accepts the first $d$. Put $Z=S_{d+1}$, the first available offer after the root has filled up (Figure~\ref{fig:interval}). Then $Z\sim\operatorname{Gamma}(d+1,1)$, and, conditional on $Z=z$, the first $d$ points have the same distribution as $d$ independent uniform samples from $[0,z]$, arranged in increasing order. Indeed, the joint density of the first $d+1$ arrival times is $e^{-z}$ on the simplex $0<s_1<\cdots<s_d<z$, so conditional on the last time $z$ the density on this simplex is constant. This is precisely the density of the ordered uniform samples.

Put the $d$ accepted edges in a uniformly random order, independently of the tree. Conditional on $Z$, their transformed times are now independent uniform samples on $[0,Z]$. In particular the first two have exactly the joint law of $(X,Y)$ in~\eqref{eq:pair}. For any $h\in L^2(\nu)$, the law of total covariance gives
\begin{equation}\label{eq:sharedcov}
 \Cov(h(X),h(Y))=\Var\big(\E[h(X)\mid Z]\big).
\end{equation}
The right-hand side is nonnegative: all dependence between the two times comes from the fluctuations of the common interval length. Notice that $Z$ is not the saturation time of the root: it is the time of the next available offer after saturation.

Write $\kappa$ for the density of the joint law of $(X,Y)$ with respect to $\nu\otimes\nu$. We will calculate $\nu$ and $\kappa$ explicitly below. For now, the crucial point is that the two variables are conditionally independent uniform samples given $Z$.

\subsection{Following an accepted edge}\label{subsec:walk}
We have described the edge times around the root. Now suppose that we follow one of its accepted edges, with transformed time $x$, to a child $v$. What does the collection of edge times at $v$ look like?

\begin{figure}[htbp]
 \centering
 \begin{tikzpicture}[x=1.05cm,y=0.9cm,font=\small]
  \fill[black!6] (0,-.23) rectangle (7.5,.23);
  \draw[-{Stealth[length=2mm]}] (0,0)--(9,0)
 node[right] {$b$};
  \draw (0,-.12)--(0,.12) node[below=4pt] {$0$};
  \foreach \x/\i in {1.0/1,3.8/2,4.7/3,6.2/4}{
    \fill[black!80] (\x,0) circle (2.6pt);
    \node[below=5pt] at (\x,0) {$S'_{\i}$};
  }
  \draw[thick] (7.5,-.17)--(7.5,.17);
  \node[below=5pt] at (7.5,0) {$W=S'_5$};
  \draw[thick,-{Stealth[length=2mm]}] (2.6,1.08)--(2.6,.15);
  \fill (2.6,0) circle (2.6pt);
  \node[above] at (2.6,1.08) {incoming edge $x$};
  \node[below=5pt] at (2.6,0) {$x$};
  \node[above] at (7.5,.3) {$W>x$};
  \draw[black!65] (0,-.65)--(0,-.83)--(7.5,-.83)--(7.5,-.65);
\node[below] at (3.75,-.83)
 {$d-1$ independent uniform child times, given $W$ ($d=5$)};
 \end{tikzpicture}
 \caption{At a vertex reached along an accepted edge of time $x$ (here $d=5$), the first four available child offers are accepted. The fifth available child offer, at time $W$, must be later than $x$. The four child times, given $W$, are uniform in random order.}\label{fig:incoming}
\end{figure}
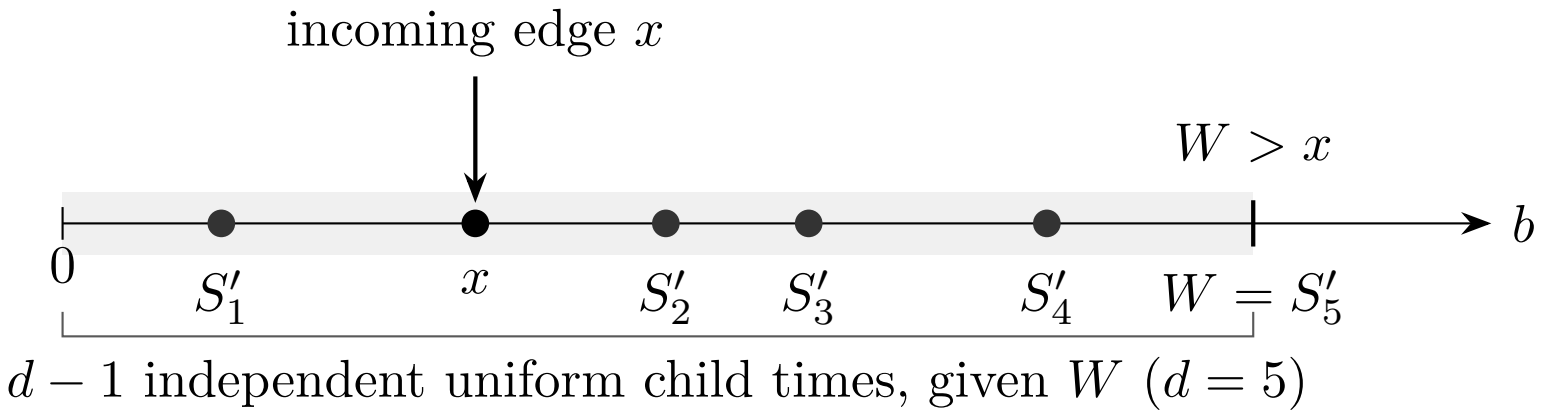

Consider the available offers from the children of $v$. Before conditioning on the acceptance of the incoming edge, these form a fresh rate-one Poisson process. Let $W$ be its $d$th point, so $W\sim\operatorname{Gamma}(d,1)$. The vertex $v$ has room for the incoming edge at time $x$ precisely when $W>x$. Under this condition the other $d-1$ accepted edges are exactly the first $d-1$ available child offers: the incoming edge takes the remaining place. This holds regardless of where $x$ falls among those first $d-1$ points (Figure~\ref{fig:incoming}).

The experiment at the new vertex is therefore as follows: draw $W\sim\operatorname{Gamma}(d,1)$ conditioned on $W>x$, then draw $d-1$ independent uniform points in $[0,W]$ to obtain its remaining incident edge times, in random order.

This is exactly the conditional version of the root experiment. Indeed, given that the time of a uniformly chosen edge at the root is $x$, the density of its interval length $Z$ is proportional to
\[
 z^de^{-z}\cdot\frac{1}{z}\,\mathbf 1_{\{z>x\}}
 =z^{d-1}e^{-z}\,\mathbf 1_{\{z>x\}}.
\]
Thus $Z\mid X=x$ has the same law as $W\mid W>x$. The other $d-1$ points at the root, conditional on this interval, are still independent uniform samples. In particular, conditional on the time of one incident edge, the law of the remaining times is the same at the root and at a newly reached vertex.

Why can we repeat this construction down the tree? Expose the child offer times and, for each offer, reveal only whether the child is available at that time. Conditional on these data, the descendant trees remain independent: each availability condition concerns only its own descendant tree. Which children are accepted is completely determined by the available offer times and, when present, the time of the parent edge. In particular, conditioning on acceptance of the parent edge introduces no further restrictions on the descendant trees once these data are known.

Consequently, when we retain a child edge of time $y$, the only information we have acquired about its descendant tree is that the child was available at $y$. Its conditional law is that of a fresh tree conditioned on availability at $y$. The same statement holds jointly for any finite collection of retained children: their conditional laws are independent and depend only on their own offer times. Therefore the conditional independence and these laws remain valid when we discard the other exposure data. This is what allows us to explore each accepted branch in turn, using only the time of the edge by which we enter it.

The transformed time runs to infinity, and the available child offers at each vertex form an infinite rate-one Poisson process. Even when its parent edge is present, every vertex eventually fills up. This holds simultaneously at all vertices by countability. Hence, for $d\ge2$, the root component $\mathcal T(\infty)$ is the infinite $d$-regular tree.

\begin{proposition}[The time-labelled tree and its path chain]\label{prop:chain}
The time-labelled tree $\mathcal T(\infty)$, with transformed edge times and children put in random order, has the following recursive description. At its root, take $Z\sim\operatorname{Gamma}(d+1,1)$ and sample $d$ independent uniform times in $[0,Z]$. At every subsequent vertex reached along an edge of time $x$, sample $W\sim\operatorname{Gamma}(d,1)$ conditioned on $W>x$, and then sample its $d-1$ child edge times independently and uniformly in $[0,W]$. Use fresh randomness at each vertex conditional on the time of its parent edge.

Choose a uniformly random first edge from the root and, thereafter, a uniformly random continuation other than the edge just traversed. The successive edge times $X_0,X_1,\ldots$ form a stationary reversible Markov chain with marginal law $\nu$ and transition law
\begin{equation}\label{eq:transition}
 P(x,\dd y)=\Prob(Y\in\dd y\mid X=x)=\kappa(x,y)\nu(\dd y).
\end{equation}
Here $(X,Y)$ is the pair in~\eqref{eq:pair}.
\end{proposition}

\begin{proof}
The recursive description follows from the preceding root and incoming-edge experiments and the deferred exposure of the selected descendant trees, inductively to any fixed depth. The non-backtracking walk on a tree visits a new vertex at every step. Its first edge has law $\nu$; at every subsequent vertex the continuation is governed by the conditional experiment $Y\mid X=x$, depending on the past only through the incoming time $x$. This gives the Markov property. The joint law $\nu(\dd x)P(x,\dd y)$ is the exchangeable law of $(X,Y)$, proving stationarity and reversibility.
\end{proof}

This chain thus records actual edge times along a typical path in the limiting tree. It is not a chain of vertices, nor does it describe a walk conditioned to close into a cycle. To use it in the cycle calculation, we will need the explicit formula for its transition density.

\subsection{The transition density}\label{subsec:density}
Integrating out $Z$, whose density is $z^de^{-z}/d!$, gives
\begin{align}
 \nu(\dd x)&=\frac{F_d(x)}d\dd x,\label{eq:marginal}\\
 \Prob(X\in\dd x,Y\in\dd y)&=\frac{F_{d-1}(\max\{x,y\})}{d(d-1)}\dd x\dd y,\label{eq:joint}\\
 \kappa(x,y)&=\frac{d F_{d-1}(\max\{x,y\})}{(d-1) F_d(x)F_d(y)}.\label{eq:kernel}
\end{align}
Indeed, the marginal and joint Lebesgue densities are respectively
\[
 \int_x^\infty\frac{1}{z}\frac{z^de^{-z}}{d!}\dd z,
 \qquad \int_{\max\{x,y\}}^\infty\frac{1}{z^2}\frac{z^de^{-z}}{d!}\dd z,
\]
and the third formula is the ratio of the joint density to the product of the marginal densities. In particular $\kappa$ is symmetric and $\int\kappa(x,y)\nu(\dd y)=1$. It is a density relative to the typical edge-time law $\nu$, not to Lebesgue measure. Independence of consecutive edge times would correspond to $\kappa\equiv1$. The next section explains how this density enters the rate of formation of cycles.

\section{The rate of formation of cycles}\label{sec:formation}

\subsection{Count paths, not rare returns}\label{subsec:rate}
Let us now return to the finite graph $H_n(t)$. One might try to count cycles by starting a non-backtracking walk in this graph and asking when it returns to its starting point. But this would require estimates on the scale $1/n$, not supplied by ordinary local convergence. Also, a return after $\ell$ steps could be caused by going around a shorter cycle more than once. We will avoid both issues by looking at the rate at which new cycles are created.

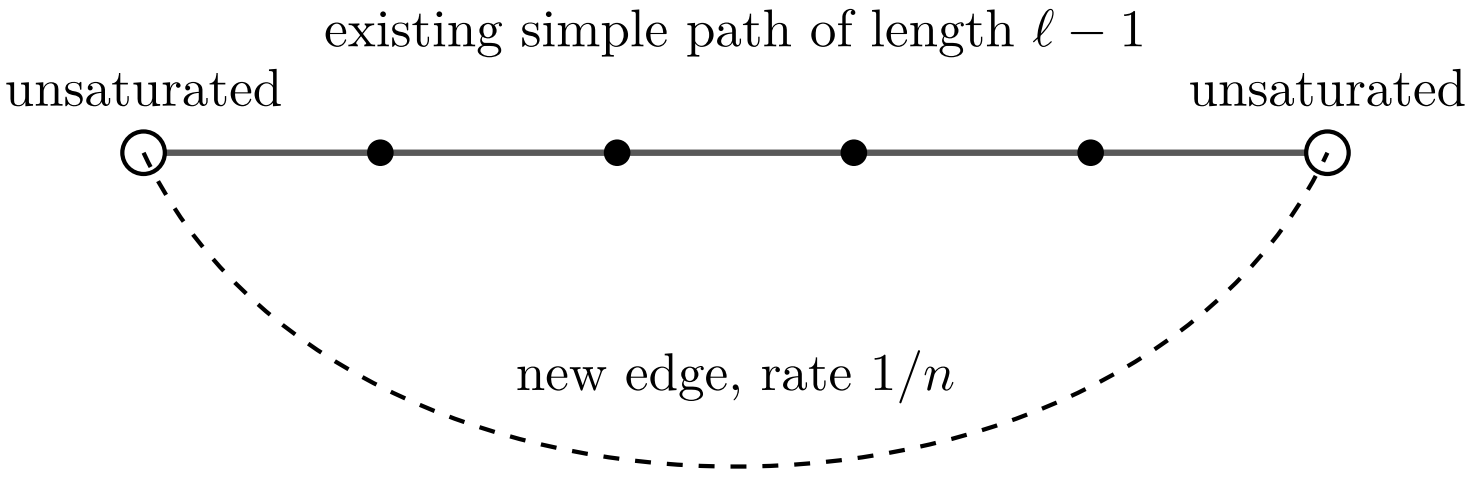
\begin{figure}[htbp]
 \centering
 \begin{tikzpicture}[x=1.08cm,y=1cm,font=\small]
  \draw[very thick,black!65] (0,0)--(1.45,0)--(2.9,0)--(4.35,0)--(5.8,0)--(7.25,0);
  \foreach \x in {1.45,2.9,4.35,5.8}{\fill (\x,0) circle (2.5pt);}
  \foreach \x in {0,7.25}{\draw[thick,fill=white] (\x,0) circle (4pt);}
  \draw[thick,dashed] (0,0) to[out=-65,in=-115] (7.25,0);
  \node[below=4pt] at (3.625,-1.03) {new edge, rate $1/n$};
  \node[above=5pt] at (0,0) {unsaturated};
  \node[above=5pt] at (7.25,0) {unsaturated};
  \node[above] at (3.625,.5) {existing simple path of length $\ell-1$};
 \end{tikzpicture}
 \caption{A cycle is created when a new edge joins the
unsaturated, non-adjacent endpoints of an existing simple path.
Restricting to simple paths ensures that the resulting cycle
has exactly $\ell$ distinct vertices.}\label{fig:closing}
\end{figure}

Fix $\ell\ge3$. At time $t$, let $A_{\ell,n}(t)$ count all
oriented simple paths of length $\ell-1$ in $H_n(t)$ whose
endpoints are unsaturated and not adjacent (so the path has
not yet been closed into a cycle).
If such a pair of endpoints is joined by a new edge, the
path becomes a cycle of length $\ell$ (Figure~\ref{fig:closing}).
By Section~\ref{subsec:clocks}, the missing edge has
instantaneous rate $1/n$ in the original time coordinate. 
Each unoriented path has two orientations. Thus, conditional
on the current graph, the instantaneous expected rate of
increase of the number of $\ell$-cycles is exactly 
\begin{equation}\label{eq:rate}
 R_{\ell,n}(t)=\frac{A_{\ell,n}(t)}{2n}.
\end{equation}
If an edge completes several cycles at once, each of them is counted in this formula. (Strictly speaking, the instantaneous rate refers to the state immediately before time $t$.)

The advantage of~\eqref{eq:rate} is that $A_{\ell,n}(t)$
can be expressed as the sum of a bounded local statistic
over all vertices. Indeed, the number of qualifying paths
starting at a vertex is determined by its radius-$\ell$
neighbourhood (which includes the degrees of the path
endpoints) and is bounded above by $d(d-1)^{\ell-2}$.
Lemma~\ref{lem:local} gives the limit of the expectation of the
average $A_{\ell,n}(t)/n$. To control its variance, sample two
vertices independently and uniformly: the expected product
of their contributions is the second moment of the average,
and tends to the square of the limiting expectation by the
two-root version of the lemma. Thus the variance tends to zero,
yielding convergence in $L^2$ and hence in $L^1$.
In particular, for each fixed $t$,
\begin{equation}\label{eq:rateconv}
 R_{\ell,n}(t)\xrightarrow{L^1} R_\ell(t),
 \qquad R_\ell(t)=\frac12\E[B_\ell(t)],
\end{equation}
where $B_\ell(t)$ is the number of simple paths of length
$\ell-1$ starting at the root of $\mathcal T(t)$ with both
endpoints unsaturated. Since $\mathcal T(t)$ is a tree and
$\ell\ge3$, the endpoints of such a path are automatically
non-adjacent.

Both $R_{\ell,n}(t)$ and $R_\ell(t)$ are bounded above by
$d(d-1)^{\ell-2}/2$, uniformly in $n$ and $t$.
We obtain the limiting cycle mean by integrating the rate:
\begin{equation}\label{eq:meanrate}
 \mu_\ell(T):=\lim_{n\to\infty}\E C_\ell(H_n(T))
 =\int_0^T R_\ell(t)\dd t.
\end{equation}
Indeed, the exact drift~\eqref{eq:rate} gives
$\E C_\ell(H_n(T))=\int_0^T\E R_{\ell,n}(t)\dd t$,
and we may pass to the limit by dominated convergence.

The rate description also explains the Poisson law. Individual cycle-creating offers are rare, but their aggregate rate has the deterministic limit~\eqref{eq:rateconv}. A jump completing two distinct cycles would produce a connected graph of bounded size with more edges than vertices. Such subgraphs have expected number $O(1/n)$ in the graph of offers by time $T$. Thus multiple-cycle jumps are negligible. Appendix~\ref{app:poisson} turns these observations into a Poisson limit using a short generating-function argument.

\begin{proposition}[Fixed-time cycle law]\label{prop:poisson}
For each fixed $\ell\ge3$ and $T<\infty$,
\[
 C_\ell(H_n(T))\xrightarrow{\mathrm d}\Poi(\mu_\ell(T)),
\]
where $\mu_\ell(T)$ is given by~\eqref{eq:meanrate}.
\end{proposition}

We emphasize the order of the limits. No approximation for lengths or times growing with $n$ is being asserted. We will only need fixed $\ell$ and $T$, because cycles already formed by time $T$ will never disappear.

\subsection{When is a path ready to close?}\label{subsec:endpoints}
To compute the deterministic rate $R_\ell(t)$ in~\eqref{eq:rateconv}, we return to the limiting tree. It is convenient to work with the completed tree $\mathcal T(\infty)$ because the number of paths starting at its root is fixed: there are exactly $d(d-1)^{\ell-2}$ oriented non-backtracking paths of length $\ell-1$. Choose one uniformly and ask whether all its edges are already present and both its endpoints are still unsaturated at time $t$. In this way we count the qualifying paths in $\mathcal T(t)$. The limiting tree contains no cycles itself; it describes the abundance of paths that are ready to become cycles in the finite graph.

Let $X_0,\ldots,X_{\ell-2}$ be the transformed edge times on the chosen path, with the stationary Markov chain law from Proposition~\ref{prop:chain}, and write
\[
 b=b(t),\qquad L=\max_{0\le i\le\ell-2}X_i.
\]
The path is present at time $t$ precisely when $L\le b$. We also need the probability that a path endpoint has room for another edge at time $b$, given that its one path edge has time $x\le b$.

By the conditional experiments in Section~\ref{subsec:walk}, the remaining incident edge times at either endpoint have the same law as the first $d-1$ points of a rate-one Poisson process, conditional on its $d$th point being later than $x$. For the endpoint to be unsaturated at $b$, not all of those $d-1$ points may have appeared by $b$; equivalently, the Poisson process must have at most $d-2$ points by $b$. Since $b\ge x$, the latter event implies the conditioning event. Consequently the required probability is
\begin{equation}\label{eq:eta}
 \eta_b(x)=\frac{F_{d-1}(b)}{F_d(x)},\qquad 0\le x\le b.
\end{equation}

Moreover, conditional on the path times, the collections of the other edge times at its two endpoints are independent. Indeed, in the recursive construction of Proposition~\ref{prop:chain}, the branch entered from the root depends on the root's other edge times only through the first edge time. At the final vertex the remaining edge times are generated with fresh randomness conditional on the incoming edge time. By the deferred-exposure argument in Section~\ref{subsec:walk}, one may expose the path first and the other incident edges at its endpoints afterwards. The two endpoints therefore contribute separate factors of~\eqref{eq:eta}.

It follows that the limiting cycle-formation rate is
\begin{equation}\label{eq:ratepath}
 \boxed{\displaystyle R_\ell(t)=\frac{d(d-1)^{\ell-2}}2\,
 \E\left[\mathbf 1_{\{L\le b\}}
 \eta_b(X_0)\eta_b(X_{\ell-2})\right].}
\end{equation}
(We may extend $\eta_b$ by zero for $x>b$.) The factor $d(d-1)^{\ell-2}$ counts paths; the expectation is the probability that a typical one is ready to close. The remaining factor $1/2$ accounts for the two orientations of each path. This formula is the direct link between the walk on the limiting tree and the rate of cycle formation in the finite graph.

\subsection{Counting each cycle by its last edge}\label{subsec:symmetry}
It is useful to express~\eqref{eq:ratepath} in terms of the transition density $\kappa$. For $x\le b$, formulas~\eqref{eq:kernel} and~\eqref{eq:eta} give
\begin{equation}\label{eq:etaker}
 \eta_b(x)=\frac{(d-1)F_d(b)}d\,\kappa(x,b).
\end{equation}
There is a direct probabilistic explanation of this identity.
Consider a vertex reached along an accepted edge of time $x$.
Each of its other $d-1$ accepted edges has time density
$p_{Y\mid X=x}(b)=\kappa(x,b)F_d(b)/d$.
Thus the expected number of these edges with times in a small
interval $[b,b+\varepsilon]$, for $b>x$, is
\[
 (d-1)p_{Y\mid X=x}(b)\varepsilon+o(\varepsilon).
\]
On the other hand, conditioning on the acceptance of the
incoming edge at time $x$ does not affect the available
child offers after $x$. In the new time coordinate they
continue to arrive at rate one. Such an offer at time $b>x$
is accepted precisely when the vertex is still unsaturated,
which has probability $\eta_b(x)$. Hence the expected number
of accepted offers in the small interval is
$\eta_b(x)\varepsilon+o(\varepsilon)$.
Equating the two expressions gives~\eqref{eq:etaker}.

Use $\dd t=\dd b/F_d(b)$ from~\eqref{eq:ode} and $\nu(\dd b)=F_d(b)\dd b/d$ from~\eqref{eq:marginal}. Substituting~\eqref{eq:etaker} into~\eqref{eq:ratepath}, and then integrating the rate, yields
\begin{equation}\label{eq:meanlast}
 \mu_\ell(T)=\frac{(d-1)^\ell}{2}\,
 \E\left[\mathbf 1_{\{L\le b(T)\}}
 \int_L^{b(T)}\kappa(X_0,z)\kappa(X_{\ell-2},z)\nu(\dd z)\right].
\end{equation}
Both endpoints must accommodate the \emph{same} closing time $z$, and the integration starts at $L$ because the closing edge must be later than all the other edges of the path.

The restriction $z\ge L$ expresses the chronological nature of the calculation. To evaluate the integral, we can remove it by symmetry. The joint law of the path labels has density
\[
 \prod_{i=0}^{\ell-3}\kappa(x_i,x_{i+1})
 \quad\text{with respect to }\nu^{\otimes(\ell-1)}.
\]
The two additional factors in~\eqref{eq:meanlast} complete this product around a cycle. Put $x_{\ell-1}=z$ and $x_\ell=x_0$. The cyclic product $\prod_{i=0}^{\ell-1}\kappa(x_i,x_{i+1})$ is invariant under cyclic shifts of the $\ell$ time variables. The reference measure $\nu^{\otimes\ell}$ is invariant under the same shifts, and almost surely the largest time is unique. The $\ell$ regions specifying which time is largest therefore have equal integrals. If we remove the requirement that the designated closing edge arrives last, then the integral gets multiplied by $\ell$, and we obtain
\begin{equation}\label{eq:cyclic}
 \boxed{\displaystyle
 \mu_\ell(T)=\frac{(d-1)^\ell}{2\ell}
 \int_{[0,b(T)]^\ell}
 \prod_{i=0}^{\ell-1}\kappa(x_i,x_{i+1})\prod_{i=0}^{\ell-1}\nu(\dd x_i),
 \qquad x_\ell=x_0.}
\end{equation}
The factor $1/(2\ell)$ has the usual interpretation: after dropping the last-edge restriction, each cycle has $\ell$ choices of designated edge and two orientations. Formula~\eqref{eq:cyclic} is simply the symmetrized form of~\eqref{eq:meanlast}. We will use the symmetry to relate it to correlations, without making any assumption about the time labels on a path conditioned to form a cycle.

Let
\[
 m_\ell=\lim_{T\to\infty}\mu_\ell(T).
\]
The limit exists by monotonicity and is finite (see Appendix~\ref{app:finite}), although finiteness is not needed for our separation argument. Recall the order of limits: $n\to\infty$ for each fixed time $T$, then $T\to\infty$. We do not assert that the expected cycle count in the final finite graph converges to $m_\ell$.

\subsection{An example: triangles in the 2-process}
Before using~\eqref{eq:cyclic} to study longer cycles, let us see what it gives in the simplest case, $d=2$ and $\ell=3$. Here $F_2(x)=(1+x)e^{-x}$ and $F_1(x)=e^{-x}$. Substituting~\eqref{eq:marginal} and~\eqref{eq:kernel} into~\eqref{eq:cyclic} and letting $T\to\infty$, we obtain
\[
 m_3=\frac16\int_{[0,\infty)^3}
 \frac{e^{-(\max_i x_i-\min_i x_i)}}{(1+x_1)(1+x_2)(1+x_3)}
 \dd x_1\dd x_2\dd x_3.
\]
The integrand is symmetric, so we may integrate over $x_1<x_2<x_3$ and drop the factor $1/6$. Integrating over the middle variable $x_2$, then putting $a=1+x_1$ and $s=x_3-x_1$, gives
\[
 m_3=\int_0^\infty e^{-s}\int_1^\infty
 \frac{\log(1+s/a)}{a(a+s)}\dd a\dd s.
\]
Since $\frac{\dd}{\dd a}\log(1+s/a)=-s/(a(a+s))$, the inner integral equals $\log^2(1+s)/(2s)$. Thus
\[
 m_3=\frac12\int_0^\infty\frac{\log^2(1+s)}{se^s}\dd s
 \approx 0.1887353494.
\]
This is precisely the limiting expected number of triangles
in the final $2$-process obtained by Ruci\'nski and
Wormald~\cite[Theorem~1]{rw97}, in contrast to the uniform
mean $1/6$.

\section{Cycles as a measure of dependence}\label{sec:correlation}

\subsection{Cutting a cycle in two}\label{subsec:cut}
Recall the uniform cycle mean $\lambda_\ell=(d-1)^\ell/(2\ell)$
and the limiting mean $m_\ell=\lim_{T\to\infty}\mu_\ell(T)$.

For $s\ge1$, let $\kappa_s$ be the $s$-step transition density of the stationary chain in Proposition~\ref{prop:chain} with respect to its stationary law $\nu$, so $\kappa_1=\kappa$. Equivalently, $\kappa_s$ is the density of the joint law of $(X_0,X_s)$ relative to the product law $\nu\otimes\nu$. Reversibility gives $\kappa_s(x,y)=\kappa_s(y,x)$ almost everywhere.

\begin{proposition}[Cycle excess and dependence]\label{prop:distance}
For every $d\ge2$ and $s\ge2$,
\begin{equation}\label{eq:distance}
 \boxed{\displaystyle
 \frac{m_{2s}}{\lambda_{2s}}-1
 =\iint(\kappa_s(x,y)-1)^2\,\nu(\dd x)\nu(\dd y).}
\end{equation}
\end{proposition}

\begin{proof}
Let $T\to\infty$ in~\eqref{eq:cyclic} by monotone convergence. For $\ell=2s$, cut the cyclic product into two paths of $s$ transitions, with common endpoint variables $x$ and $y$. Integrating over the intermediate variables of the first path yields $\kappa_s(x,y)$; doing the same for the second yields $\kappa_s(y,x)$. Since the integrand is nonnegative, we may change the order of integration.
\[
 \frac{m_{2s}}{\lambda_{2s}}
 =\iint\kappa_s(x,y)\kappa_s(y,x)\,\nu(\dd x)\nu(\dd y)
 =\iint\kappa_s(x,y)^2\,\nu(\dd x)\nu(\dd y).
\]
Since $\iint\kappa_s(x,y)\nu(\dd x)\nu(\dd y)=1$, subtracting one gives~\eqref{eq:distance}. The identity holds in $[0,\infty]$ even without an a priori finiteness bound; Appendix~\ref{app:finite} shows that both sides are finite.
\end{proof}

The right-hand side of~\eqref{eq:distance} is the chi-squared divergence of the joint law of $(X_0,X_s)$ from the product law. In particular, the even-cycle mean is at least the uniform baseline, and equality holds exactly when the two edge times are independent. This is the connection we were looking for: dependence between times along the limiting tree can be detected through an unlabelled graph statistic. The excess does not have to be a positive fraction of the uniform mean as the length grows. It only has to dominate its fluctuations.

\subsection{A correlation cannot decay too fast}\label{subsec:correlation}
We do not need to estimate the full two-variable density $\kappa_s$. Any single observable that carries information about the edge times provides a lower bound in~\eqref{eq:distance}.

\begin{lemma}\label{lem:excess}
Let $h\in L^2(\nu)$ have positive variance, and write $\varrho=\Corr(h(X),h(Y))$, where $(X,Y)$ is the pair in~\eqref{eq:pair}. For every even $\ell\ge4$,
\begin{equation}\label{eq:excess}
 m_\ell\ge \lambda_\ell(1+\varrho^\ell).
\end{equation}
\end{lemma}

\begin{proof}
Normalize $h$ so that $\E[h(X)]=0$ and $\E[h(X)^2]=1$, and set $c_s=\E[h(X_0)h(X_s)]$ for $s\ge0$. In particular, $c_0=1$ and $c_1=\varrho$.

Let $\xi,\xi'$ be independent samples from $\nu$, and fix $s\ge2$. The density of the joint law of $(X_0,X_s)$ relative to $\nu\otimes\nu$ is $\kappa_s$. Therefore
\[
 c_s=\E[\kappa_s(\xi,\xi')h(\xi)h(\xi')].
\]
By independence and the zero-mean assumption, $\E[h(\xi)h(\xi')]=0$. We can thus subtract one from the density. Applying Cauchy--Schwarz and then using the unit-variance assumption, we get
\begin{align*}
 c_s^2&=\big(\E[(\kappa_s(\xi,\xi')-1)h(\xi)h(\xi')]\big)^2\\
 &\le\E[(\kappa_s(\xi,\xi')-1)^2]\,\E[h(\xi)^2h(\xi')^2]\\
 &=\E[(\kappa_s(\xi,\xi')-1)^2].
\end{align*}
In view of~\eqref{eq:distance}, this says that, for $s\ge2$,
\begin{equation}\label{eq:cs1}
 \frac{m_{2s}}{\lambda_{2s}}-1\ge c_s^2.
\end{equation}

It remains to relate the correlations at long distances to the one-step correlation. We will show that $c_s\ge\varrho^s$ for every $s\ge1$. The key is that a step of our chain can be broken into two parts: given a point $X$, sample the interval length $Z$ from its conditional law, then sample the next point $Y$ uniformly in that interval. This extra structure, beyond reversibility, controls correlations.

For a function $f\in L^2(\nu)$, write $Pf(x)=\E[f(Y)\mid X=x]$ and $P^k f$ for $k$ successive applications (with $P^0 f=f$). These functions are square-integrable by Jensen's inequality and stationarity. Write $\langle f,g\rangle=\E[f(X)g(X)]$. Reversibility gives $\langle f,Pg\rangle=\langle Pf,g\rangle$, and the Markov property gives $c_j=\langle h,P^j h\rangle$. In particular,
\[
 c_{2k}=\E[(P^k h(X))^2],\qquad
 c_{2k+1}=\E\left[\E[P^k h(X)\mid Z]^2\right],
\]
where the second identity uses the conditional independence of $X$ and $Y$ given $Z$. Both quantities are nonnegative.

We claim that $(c_j)_{j\ge0}$ is log-convex, that is,
\begin{equation}\label{eq:logconvex}
 c_j^2\le c_{j-1}c_{j+1}\qquad(j\ge1).
\end{equation}
For odd indices, this follows by applying Cauchy--Schwarz to two functions of $X$:
\[
 c_{2k+1}^2=\langle P^k h,P^{k+1}h\rangle^2
 \le c_{2k}c_{2k+2}\qquad(k\ge0).
\]
For even indices we use the shared interval. Conditional independence gives, for any $f,g\in L^2(\nu)$,
\[
 \langle f,Pg\rangle=\E\big[\E[f(X)\mid Z]\,\E[g(X)\mid Z]\big].
\]
Applying Cauchy--Schwarz to the two conditional expectations, with $f=P^{k-1}h$ and $g=P^k h$, gives
\[
 c_{2k}^2=\langle P^{k-1}h,P(P^k h)\rangle^2
 \le c_{2k-1}c_{2k+1}\qquad(k\ge1).
\]
This proves~\eqref{eq:logconvex}. If $\varrho>0$, all the $c_j$ are positive by induction, and log-convexity gives $c_{j+1}/c_j\ge c_j/c_{j-1}\ge\cdots\ge c_1/c_0=\varrho$. Hence $c_s\ge\varrho^s$. The case $\varrho=0$ follows from nonnegativity. Substitution into~\eqref{eq:cs1} proves~\eqref{eq:excess} for every even $\ell\ge4$.
\end{proof}

\subsection{When does the excess become visible?}\label{subsec:separation}
The lemma supplies an extra contribution of at least $((d-1)\varrho)^\ell/(2\ell)$ to the limiting cycle mean. Relative to the standard deviation of the uniform Poisson count, this lower bound is
\[
 \frac{((d-1)\varrho)^\ell/(2\ell)}{(d-1)^{\ell/2}/\sqrt{2\ell}}
 =\frac{(\sqrt{d-1}\,\varrho)^\ell}{\sqrt{2\ell}}.
\]
This grows without bound if $\varrho>1/\sqrt{d-1}$, exactly the correlation criterion. We now turn these limiting cycle estimates into a separation of the two finite-graph laws, using only fixed lengths and fixed times.

\begin{proof}[Proof of Proposition~\ref{prop:criterion}]
Suppose~\eqref{eq:criterion} holds, and put $\beta=(d-1)\varrho>\sqrt{d-1}$. For each even $\ell\ge4$, choose a finite time $T_\ell$ so large that, by Lemma~\ref{lem:excess},
\[
 \mu_\ell(T_\ell)\ge\lambda_\ell+\frac{\beta^\ell}{4\ell}.
\]
Set $\delta_\ell=\beta^\ell/(8\ell)$ and use the threshold $\lambda_\ell+\delta_\ell$. By the uniform Poisson limit~\eqref{eq:uniform} and Chebyshev's inequality, the limiting probability of exceeding the threshold in the uniform model is at most $\lambda_\ell/\delta_\ell^2$. On the other hand, all cycles present at time $T_\ell$ survive to the end of the $d$-process. By Proposition~\ref{prop:poisson}, stochastic monotonicity of Poisson variables in their mean, and Chebyshev's inequality, the limsup of the probability of falling below or at the threshold in the process model is at most $(\lambda_\ell+2\delta_\ell)/\delta_\ell^2$. The thresholds cause no convergence issue for integer-valued counts. Both bounds tend to zero along our lengths, since
\[
 \frac{\lambda_\ell}{\delta_\ell^2}=32\ell\left(\frac{d-1}{\beta^2}\right)^\ell,
 \qquad \frac2{\delta_\ell}=\frac{16\ell}{\beta^\ell}.
\]

These are bounds after taking $n\to\infty$ at each fixed length and time. To obtain a single sequence of separating events, take increasing even lengths $\ell_j$ so that both limiting error bounds are below $1/(2j)$, and then strictly increasing $N_j\to\infty$ so that both actual errors at length $\ell_j$ are below $1/j$ for every admissible $n\ge N_j$. Set $\ell(n)=\ell_j$ for $N_j\le n<N_{j+1}$ (arbitrarily for smaller $n$). This proves the claimed limits for $\Ulaw$ and $\Plaw$. The probabilities of the separating events tend to zero and one in the two models, respectively, proving asymptotic singularity and failure of contiguity in both directions.
\end{proof}

\section{Finding a sufficiently correlated observable}\label{sec:powers}
The random graph argument is finished. It remains to find a function of one uniform point in a random interval that reveals enough about the interval length to satisfy~\eqref{eq:criterion}.

A first attempt would be to use the point itself. From $X=ZU$, $Y=ZV$ we have
\[
 \Cov(X,Y)=\frac{d+1}{4},\qquad
 \Var(X)=\frac{(d+1)(d+5)}{12},\qquad
 \Corr(X,Y)=\frac3{d+5}.
\]
The correlation is only of order $1/d$, whereas we need order $1/\sqrt d$. The reason is that $Z$ has mean $d+1$ and standard deviation $\sqrt{d+1}$. Most of the variation in $X$ comes from the independent uniform factor $U$, whose effect is on scale $d$, not from the shared random factor $Z$.

However, points near the right end of the interval are particularly informative about its length. A simple way to give them more weight is to use powers: $h(x)=x^k$. Since $\E[X^k\mid Z]=Z^k/(k+1)$, identity~\eqref{eq:sharedcov} gives
\[
 \Corr(X^k,Y^k)=\frac{\Var(\E[X^k\mid Z])}{\Var(X^k)}
 =\Corr(X^k,Z^k)^2.
\]
Indeed, $\Cov(X^k,Z^k)=\Var(Z^k)/(k+1)$. The problem is thus to find an observable of a single uniform point that reveals as much as possible about the interval length. In the product representation,
\[
 X^k=Z^kU^k,\qquad Y^k=Z^kV^k.
\]
A relative fluctuation of size $1/\sqrt d$ in $Z$ is amplified in $Z^k$ by a factor of order $\exp(k/\sqrt d)$. Thus $k\asymp\sqrt d$ is the scale on which the shared interval length has a substantial effect. But a very large power also selects a very narrow range of uniform points near the right endpoint, making the independent factors highly variable relative to their means. The moment calculation below quantifies this trade-off.

\subsection{The correlation of two powers}
By independence,
\begin{align*}
 \Cov(X^k,Y^k)&=(\E U^k)^2\big(\E Z^{2k}-(\E Z^k)^2\big),\\
 \Var(X^k)&=\E U^{2k}\,\E Z^{2k}-(\E U^k)^2(\E Z^k)^2.
\end{align*}
It is convenient to divide both expressions by $\E U^{2k}\,\E Z^{2k}$. Using the moments $\E U^j=1/(j+1)$ and $\E Z^j=(d+1)\cdots(d+j)$, define
\begin{equation}\label{eq:ratios}
 \alpha_k=\frac{(\E U^k)^2}{\E U^{2k}}=\frac{2k+1}{(k+1)^2},
 \qquad \zeta_{d,k}=\frac{(\E Z^k)^2}{\E Z^{2k}}=
 \prod_{j=1}^k\frac{d+j}{d+k+j}.
\end{equation}
We obtain the exact formula
\begin{equation}\label{eq:powercorr}
 \Corr(X^k,Y^k)=\frac{\alpha_k(1-\zeta_{d,k})}{1-\alpha_k\zeta_{d,k}}.
\end{equation}
The factor $1-\zeta_{d,k}=\Var(Z^k)/\E Z^{2k}$ measures the relative variation of the shared random factor. The factor $\alpha_k$ is the squared mean of the independent factor $U^k$ relative to its second moment. We want the first factor to be large without making the second too small.

To understand this scale more precisely, suppose $d\to\infty$ and $k/\sqrt d\to c>0$. Then $\sqrt d\,\alpha_k\to 2/c$ and
\[
 \log \zeta_{d,k}=-\sum_{j=1}^k\log\left(1+\frac{k}{d+j}\right)\longrightarrow-c^2.
\]
Indeed, the sum of the linear terms is asymptotic to $k^2/d$, while the sum of the quadratic error terms is $O(k^3/d^2)=o(1)$. Thus~\eqref{eq:powercorr} gives
\begin{equation}\label{eq:asymptotic}
 \sqrt{d-1}\,\Corr(X^k,Y^k)\longrightarrow\frac{2(1-e^{-c^2})}{c}.
\end{equation}
When $c$ is small, this expression behaves like $2c$: we have not amplified the shared fluctuations enough. When $c$ is large, it behaves like $2/c$: the independent factors obscure the shared signal. At $c=1$, the expression is $2(1-e^{-1})>1$. Therefore, taking $k=\lfloor\sqrt d\rfloor+1$ establishes the correlation criterion for all sufficiently large $d$.

\subsection{The explicit threshold}
The asymptotic calculation alone proves non-contiguity for all sufficiently large fixed degrees. To obtain the explicit range in Theorem~\ref{thm:main}, we use the exact rational expression~\eqref{eq:powercorr}.

\begin{lemma}\label{lem:degrees}
For every integer $d\ge31$, with $k=\lfloor\sqrt d\rfloor+1$,
\[
 \sqrt{d-1}\,\Corr(X^k,Y^k)>1.
\]
\end{lemma}

Appendix~\ref{app:degrees} gives the verification: a crude analytic estimate suffices for $d\ge529$, and a short exact integer-arithmetic calculation handles the remaining degrees.

\begin{proof}[Proof of Theorem~\ref{thm:main}]
For a fixed $d\ge31$, Lemma~\ref{lem:degrees} verifies~\eqref{eq:criterion} with $h(x)=x^{\lfloor\sqrt d\rfloor+1}$. Apply Proposition~\ref{prop:criterion}.
\end{proof}

\section{Final remarks}\label{sec:final}
We have not determined whether $31$ is the optimal degree threshold, either for non-contiguity or for the sufficient criterion~\eqref{eq:criterion}. A failure of this criterion would not establish contiguity.

Another natural question is whether the final stages of the $d$-process create a substantial number of additional cycles. For each fixed $\ell\ge3$, we know the iterated limit $m_\ell=\lim_{T\to\infty}\lim_{n\to\infty}\E C_\ell(H_n(T))$. Is it also the limiting mean of $C_\ell(H_n(\infty))$? And does the final cycle count converge in distribution to $\Poi(m_\ell)$? A sufficient condition for both conclusions would be
\[
 \lim_{T\to\infty}\limsup_{n\to\infty}\E\big[C_\ell(H_n(\infty))-C_\ell(H_n(T))\big]=0.
\]
Our proof of separation does not require this estimate: any cycles created after time $T$ can only help us. The agreement with the classical triangle formula for $d=2$ provides one example where the iterated limiting mean is the terminal limiting mean.

\appendix
\section{Local convergence of the acceptance process}\label{app:local}
We prove Lemma~\ref{lem:local}. The purpose is to justify the limiting rooted picture at fixed times, including asymptotic independence at two roots.

\subsection{The tree of offers}
Fix $T<\infty$. Let $O_n(T)$ be the graph of all edges whose clocks have rung by $T$. It is an independent-edge graph with edge probability $p_n=1-e^{-T/n}\le T/n$. Conditional on the graph, its edge-time labels are independent with density
\[
 f_n(t)=\frac{e^{-t/n}}{n(1-e^{-T/n})},\qquad 0\le t\le T,
\]
which converges uniformly to $1/T$ when $T>0$. The case $T=0$ is trivial.

For any fixed radius $r$, the time-labelled ball about a uniformly sampled root in $O_n(T)$ converges in law to the first $r$ generations of a Poisson Galton--Watson tree of mean $T$, with independent uniform labels on $[0,T]$. The same statement holds jointly at two distinct roots, with independent limiting trees. Here is a brief justification. Breadth-first exploration of a bounded number of vertices has binomial numbers of fresh neighbours with parameters $n-O(1)$ and $p_n$, which converge to independent Poisson variables of mean $T$. The probability of any additional edge within the explored bounded set, or of a new vertex being discovered twice, tends to zero. The number of explored vertices up to fixed depth $r$ is tight, since the expected number of simple paths of length $j$ from a fixed root is at most $T^j$ for $j\le r$. One can therefore truncate the exploration at a large fixed number of vertices, and then remove the truncation. For two roots explore both balls together, with the same argument; sampling the same root twice has probability $1/n$. The independent label densities converge as claimed. This is precisely the restriction to labels at most $T$ of the infinite tree of offers in Section~\ref{subsec:clocks}.

\subsection{Why acceptance decisions are local}
An edge is accepted or rejected based on the statuses of incident edges with smaller clock times. If two versions of the process agree on a set of offered edges and their labels but disagree on the acceptance of an edge in this set, either the status of an earlier incident offer differs, or an earlier incident offer was omitted in one of the versions. Iterating this observation traces a chain of incident edges with strictly decreasing labels back to a discrepancy at the boundary. All labels in a finite truncation are distinct almost surely. When comparing with the full graph, we may restrict to offers made by time $T$, since later offers do not affect earlier decisions.

Fix an inner offered-ball radius $r$ and an outer radius $r+h$. Suppose the outer ball is a tree. If a chain starting at an edge of the inner ball reaches the boundary of the outer ball, stop it the first time it reaches depth $r+h$. Consider the unique downward path from depth $r$ to that boundary vertex. Each edge of this path separates a descendant component from the inner ball. Since successive edges of the chain share a vertex, the chain cannot enter any such component without first encountering its separating edge. These components are nested, and the separating edges must therefore be encountered in order from inside to outside. Thus the $h$ edges of the downward path form a subsequence of the chain and have decreasing labels. The chain itself is not necessarily a simple path.

In the limiting offered tree, the expected number of such downward paths with decreasing labels is
\begin{equation}\label{eq:dec}
 \E[\#\text{decreasing paths from depth }r\text{ to depth }r+h]
 =\frac{T^{r+h}}{h!}.
\end{equation}
Indeed, each vertex at depth $r+h$ specifies one candidate path, the expected size of that generation is $T^{r+h}$, and the independent continuous labels on the last $h$ edges are in decreasing order with probability $1/h!$. This tends to zero as $h\to\infty$. The existence events are decreasing in $h$, since a decreasing path has decreasing prefixes. Thus almost surely, for each fixed $r$, there is an $h$ for which no such path exists; no dependency chain starting in the inner ball can reach depth $r+h$. Running the acceptance process on larger and larger finite offered balls thus stabilizes the decisions on every fixed ball. These decisions are consistent and define the limiting process up to time $T$. Apply the same argument to each of the countably many descendant trees (in particular, to any component of the tree of offers whose parent edge has not yet been offered). Taking a countable intersection over these trees, integer $T$, and radii constructs the process for all times; the decisions before a time are unchanged by deleting offers after that time.

The same truncation proves local convergence of the accepted graph. For fixed $r,h$, the outer offered balls converge to the limiting trees. The event that the outer ball is not a tree has probability tending to zero. The decreasing-path event on a fixed ball depends only on its finite time-labelled structure and strict comparisons of labels, which are continuity events for the limiting labels. Hence the probability that decisions on the inner ball can differ from those obtained by running the process on the outer ball is at most $T^{r+h}/h!+o(1)$ in the finite graph, and at most $T^{r+h}/h!$ in the limit. The truncated decisions themselves converge in distribution, again because they involve only finitely many comparisons of distinct labels.

Every accepted path of length at most $r$ from the root is also an offered path of length at most $r$. To determine the accepted ball of a specified radius, including the degrees of its boundary vertices if needed, we may take the inner offered radius one larger. First taking $n\to\infty$ for a fixed sufficiently large outer radius, and then letting $h\to\infty$, proves convergence of these accepted neighbourhoods. At two roots, use the two-root convergence of the offered balls and a union bound for the localization errors. This proves both assertions of Lemma~\ref{lem:local}.

\subsection{The local limit of the final graphs}\label{app:terminal-local}
The unlabelled local limits of the two models coincide. For the process, this follows from Lemma~\ref{lem:local}: every vertex in a fixed ball of $\mathcal T(\infty)$ attains degree $d$ by a finite time, almost surely. By first choosing a sufficiently large deterministic time and then using local convergence at that time, we obtain the same saturated tree neighbourhood with probability arbitrarily close to one in the finite graph. Subsequent edges cannot change this neighbourhood. For the uniform model, a non-tree ball of fixed radius $r$ must contain a cycle of length at most $2r+1$, and each such cycle can affect only a bounded number of roots. Since the fixed-length cycle counts are tight by~\eqref{eq:uniform}, a uniformly chosen root has a tree neighbourhood with probability tending to one. Thus both unlabelled local limits are the regular tree, even though one of the models carries correlated time labels produced by its construction.

\section{Cycle-count estimates}\label{app:poisson}
\subsection{Poisson approximation from the rate of formation}
We prove Proposition~\ref{prop:poisson} for fixed $\ell\ge3$ and $T<\infty$. Write $C_n(t)=C_\ell(H_n(t))$. Given the current graph $H$, let $\mathcal E(H)$ be the missing edges between unsaturated vertices. For $e\in\mathcal E(H)$, let $j_e(H)$ denote the number of new $\ell$-cycles that would be created by adding $e$. This is the number of unoriented simple paths of length $\ell-1$ between its endpoints. By the memoryless clock construction, each eligible edge has rate $1/n$. In evaluating instantaneous rates we use the graph immediately before the time in question; its value differs from $H_n(t)$ only at the finitely many jump times, which do not affect time integrals. Thus the conditional mean rate is $n^{-1}\sum_{e\in\mathcal E(H)} j_e(H)$, exactly~\eqref{eq:rate}.

We first bound the effect of jumps larger than one. Two distinct unoriented paths with the same endpoints have a connected union containing a cycle. For fixed $\ell$ there are only finitely many possible union types, and the number of pairs associated with any one labelled copy of such a type is bounded by a constant depending only on $\ell$. Each type has $v$ vertices and at least $v$ edges, say $e'$ edges. The expected number of its copies in $O_n(T)$ is $O(n^v (T/n)^{e'})=O(1)$. It follows that, uniformly for $0\le t\le T$,
\begin{equation}\label{eq:mult}
 \E\sum_{e\in\mathcal E(H_n(t))}\binom{j_e(H_n(t))}{2}=O(1).
\end{equation}
Equivalently, if the closing edge is included, each such pair would create a connected graph with more edges than vertices, which is negligible at fixed times. This is the only overlapping-subgraph estimate needed.

Now fix $z\in(0,1)$ and write $g_n(t)=\E[z^{C_n(t)}]$. The finite-state continuous-time graph process, with eligible-edge rates $1/n$, gives
\[
 g_n'(t)=\frac1n\E\left[z^{C_n(t)}
 \sum_{e\in\mathcal E(H_n(t))}(z^{j_e(H_n(t))}-1)\right].
\]
For every integer $j\ge0$ we have $|z^j-1-j(z-1)|\le\binom j2$ (for instance by Taylor's formula on $[z,1]$, with the cases $j=0,1$ exact). Therefore~\eqref{eq:mult} and $0\le z^{C_n(t)}\le1$ give
\begin{equation}\label{eq:pgf}
 g_n'(t)=(z-1)\E[z^{C_n(t)}R_{\ell,n}(t)]+O(n^{-1}),
\end{equation}
uniformly for $0\le t\le T$. By~\eqref{eq:rateconv} and the uniform bound on the rates,
\[
 \int_0^T\E|R_{\ell,n}(t)-R_\ell(t)|\dd t\longrightarrow0.
\]
Replacing the random rate in~\eqref{eq:pgf} by its deterministic limit thus gives $g_n'(t)=(z-1)R_\ell(t)g_n(t)+\varepsilon_n(t)$, where $\int_0^T|\varepsilon_n(t)|\dd t\to0$ and $g_n(0)=1$. The integrating-factor formula yields
\[
 g_n(T)\longrightarrow\exp\left((z-1)\int_0^T R_\ell(t)\dd t\right)
 =\exp((z-1)\mu_\ell(T)).
\]
This is the probability generating function of $\Poi(\mu_\ell(T))$. For completeness, the cycle counts are tight because their means are bounded by $Td(d-1)^{\ell-2}/2$ via the exact rate formula. Any subsequential distributional limit therefore has the displayed generating function, which determines the law. This proves the Poisson limit.

\subsection{Finiteness of the limiting cycle means}\label{app:finite}
Although it is sufficient for the main proof to allow $m_\ell=+\infty$, the means in~\eqref{eq:cyclic} have finite limits for every fixed $\ell\ge3$. We give the elementary bound here to complete the interpretation of Proposition~\ref{prop:distance}.

By~\eqref{eq:kernel} and symmetry,
\[
 \iint\kappa(x,y)^2\nu(\dd x)\nu(\dd y)
 =\frac{2}{(d-1)^2}\int_0^\infty\frac{F_{d-1}(y)^2}{F_d(y)}
 \left(\int_0^y\frac{\dd x}{F_d(x)}\right)\dd y.
\]
The integrand is bounded on compact intervals. As $y\to\infty$, $F_d(y)\sim e^{-y}y^{d-1}/(d-1)!$ and $F_{d-1}(y)/F_d(y)\sim (d-1)/y$. Moreover, $F_d'(y)/F_d(y)\to-1$, so by l'H\^opital's rule
\[
 \int_0^y\frac{\dd x}{F_d(x)}\sim\frac1{F_d(y)}.
\]
The integrand is therefore $O(y^{-2})$ at infinity, proving $\kappa\in L^2(\nu\otimes\nu)$.

For any $s\ge2$, write $\kappa_s(x,y)=\int\kappa(z,y)P^{s-1}(x,\dd z)$, where $P^{s-1}$ is the $(s-1)$-step transition law. Jensen's inequality, followed by stationarity, shows that $\|\kappa_s\|_{L^2(\nu\otimes\nu)}\le\|\kappa\|_{L^2(\nu\otimes\nu)}$. Now let $T\to\infty$ in~\eqref{eq:cyclic}, splitting the cyclic product into one step and $\ell-1$ steps as in the proof of Proposition~\ref{prop:distance}. By Cauchy--Schwarz,
\[
 \frac{m_\ell}{\lambda_\ell}=
 \iint\kappa(x,y)\kappa_{\ell-1}(y,x)\nu(\dd x)\nu(\dd y)
 \le\|\kappa\|_{L^2(\nu\otimes\nu)}^2<\infty.
\]

\section{Verification of the degree threshold}\label{app:degrees}
We prove Lemma~\ref{lem:degrees}, using~\eqref{eq:ratios}--\eqref{eq:powercorr}. Put $k=\lfloor\sqrt d\rfloor+1$. Then $(k-1)^2\le d<k^2$. We seek to prove
\[
 \sqrt{d-1}\frac{\alpha_k(1-\zeta_{d,k})}{1-\alpha_k \zeta_{d,k}}>1.
\]

First suppose $k\ge24$, which holds for $d\ge529$. Using $\log(1+u)\ge u/(1+u)$ for $u\ge0$, we get
\[
 \log \zeta_{d,k}\le-\sum_{j=1}^k\frac{k}{d+k+j}
 \le-\frac{k^2}{d+2k}\le-\frac{k}{k+2}\le-\frac{12}{13}.
\]
Moreover, $\sqrt{d-1}\ge k-2$, $\alpha_k\ge 2k/(k+1)^2$, and $1-\alpha_k\zeta_{d,k}\le1$. Therefore
\begin{align*}
 \sqrt{d-1}\frac{\alpha_k(1-\zeta_{d,k})}{1-\alpha_k\zeta_{d,k}}
 &\ge\frac{2k(k-2)}{(k+1)^2}(1-e^{-12/13})\\
 &\ge\frac{1056}{625}(1-e^{-12/13})>1.
\end{align*}
The second inequality follows from the monotonicity of the two factors $k/(k+1)$ and $(k-2)/(k+1)$. For a completely rational verification of the last inequality, the first four terms of the exponential series give $e^{12/13}>5449/2197$; hence the lower bound is greater than $3434112/3405625>1$.

The remaining range $31\le d\le528$ can be verified using exact integer arithmetic. Write
\[
 A=2k+1,\quad B=(k+1)^2,\quad
 P_0=\prod_{j=1}^k(d+j),\quad Q_0=\prod_{j=1}^k(d+k+j).
\]
The correlation in~\eqref{eq:powercorr} is $A(Q_0-P_0)/(BQ_0-AP_0)$, with positive numerator and denominator. Thus the desired strict inequality is equivalent to
\begin{equation}\label{eq:integer}
 (d-1)A^2(Q_0-P_0)^2>(BQ_0-AP_0)^2.
\end{equation}
The following complete Python code checks~\eqref{eq:integer} for every degree in the remaining range; all its operations are exact.
\begin{verbatim}
from math import isqrt, prod

for d in range(31, 529):
    k = isqrt(d) + 1
    A, B = 2*k + 1, (k + 1)**2
    P0 = prod(d + j for j in range(1, k + 1))
    Q0 = prod(d + k + j for j in range(1, k + 1))
    assert (d-1)*A*A*(Q0-P0)**2 > (B*Q0-A*P0)**2
\end{verbatim}
For example, at $d=31$, $k=6$, the exact value is
\[
 (d-1)\Corr(X^k,Y^k)=\frac{8082150}{1475297},\qquad
 \left(\frac{8082150}{1475297}\right)^2-30
 =\frac{26111476230}{2176501238209}>0.
\]
Thus the threshold degree itself is checked by one short rational calculation. Together with the analytic bound for $d\ge529$, the finite enumeration completes the proof of Lemma~\ref{lem:degrees}.

%\subsection*{Data Availability} Data sharing is not applicable to this article as no datasets were generated or analysed during the current study.

\subsection*{AI Use Declaration} The proof of the main result was developed through discussions with ChatGPT (OpenAI), which contributed mathematical ideas and arguments and assisted in refining the proof and preparing the manuscript. The authors have carefully reviewed and independently verified the mathematical arguments and take full responsibility for the content and correctness of the paper.

\end{document}